\documentclass[11pt,reqno]{amsart}
\usepackage[T1]{fontenc}
\usepackage{lmodern,amsmath,amssymb,amsthm,booktabs,microtype}
\usepackage[a4paper,textwidth=148mm,textheight=225mm,centering,headheight=15pt,headsep=18pt]{geometry}
\usepackage[hidelinks,pdfauthor={Thuy Nguyen},
  pdftitle={From degree 104 to degree 107 in the two-dimensional complex Jacobian conjecture}]{hyperref}

\newtheorem{theorem}{Theorem}[section]
\newtheorem{proposition}[theorem]{Proposition}
\newtheorem{lemma}[theorem]{Lemma}
\newtheorem{corollary}[theorem]{Corollary}
\theoremstyle{remark}
\newtheorem*{remark}{Remark}
\numberwithin{equation}{section}
\newcommand{\C}{\mathbb C}
\newcommand{\Z}{\mathbb Z}
\newcommand{\N}{\mathbb N}
\newcommand{\JC}{\mathrm{JC}_2}
\newcommand{\supp}{\operatorname{Supp}}
\newcommand{\en}{\operatorname{en}}
\newcommand{\st}{\operatorname{st}}
\newcommand{\vgg}{\cite{VGG}}
\newcommand{\arxiv}[1]{\href{https://arxiv.org/abs/#1}{arXiv:#1}}
\newcommand{\doi}[1]{\href{https://doi.org/#1}{doi:#1}}
\title[From degree 104 to degree 107]{From degree 104 to degree 107 in the\\
two-dimensional complex Jacobian conjecture}
\author{Thuy Nguyen}
\address{S\~ao Paulo State University (UNESP), S\~ao Jos\'e do Rio Preto, Brazil}
\email{bich.thuy@unesp.br}
\subjclass[2020]{Primary 14R15}
\keywords{Jacobian conjecture, polynomial automorphism, Newton polygon, regular corner}
\date{}

\begin{document}

\begin{abstract}
Let $\JC(D)$ denote the two-dimensional complex Jacobian conjecture
up to degree $D$. We prove that $\JC(100)$, $\JC(104)$ and $\JC(107)$
are equivalent. We give two proofs of $\JC(100)\Rightarrow\JC(104)$.
The first revises the author's published proof. The second avoids
Heitmann's gcd bound and extends to degree $107$.
We use the regular-corner theory of Valqui, Guccione and Guccione
to restrict the first edge of the Newton polygon.
For a standard polynomial $(m,n)$-pair $(P,Q)$ with starting
triple $(A,C,(\rho,\sigma))$, write $A=(u,v)$ and $t=\gcd(u,v)$.
When $t$ is prime, we prove that the lattice length of the
normalized segment $CA$ is coprime to $t$. We deduce that if the
corresponding leading form of $P$ is an $e$th power in
$\C[x^{1/\rho},x^{-1/\rho},y]$, then $e$ divides $m$.
Assuming $\JC(104)$, we use this to exclude a gcd of $15$ at
degree $105$ for a counterexample of minimal degree sum under the
bound $107$. For such a minimal counterexample, each of the four
degree pairs $(42,105)$, $(63,105)$, $(70,105)$ and
$(84,105)$ forces the direction $(3,-1)$. We exclude them by hand using the
multiplicity determined by two parallel edges. Our proof of the equivalence
requires no additional computer-assisted computations and is independent of
the 2022 preprint of Guccione, Guccione, Horruitiner and Valqui,
whose stronger result implies $\JC(107)$. Moh's degree-$100$
theorem now yields $\JC(107)$ as a corollary.
\end{abstract}
\maketitle

\section{Introduction}

Let $F=(f,g)$ be a polynomial mapping of $\C^2$ into itself. We call
$(f,g)$ a \emph{Jacobian pair} if
\[
 J(f,g):=f_xg_y-f_yg_x\in\C^\times.
\]
The two-dimensional complex Jacobian conjecture asserts that every
such pair satisfies $\C[f,g]=\C[x,y]$, or equivalently that $F$ has a
polynomial inverse. Write $\JC(D)$ for this assertion restricted to
mappings of degree $\deg F=\max\{\deg f,\deg g\}\le D$.

Moh~\cite{Moh} gave a proof of $\JC(100)$ in 1983.
In 2005, L.-C. Wang~\cite{Wang} revised Moh's computer-search
algorithm and recovered the same six cases. Xu~\cite[Section~8]{Xu}
later questioned whether Moh's treatment of $(99,66)$ covers all
possible splittings of the principal minor roots. We leave this question aside.
We prove Theorem~\ref{thm:main} independently of Moh's degree bound.
Corollary~\ref{cor:107} uses Moh's theorem up to degree $100$ and
yields the first proof of Corollary~\ref{cor:no-pairs}. The second
proof requires only $\JC(84)$.

In \cite[Theorem~3.6 and Proposition~3.7]{Nguyen}, the author
deduced $\JC(104)$ from $\JC(100)$ and reduced degree $105$
to four pairs. We revise and extend that argument.

\begin{theorem}\label{thm:main}
The following equivalences hold.
\[
\JC(100)\quad\Longleftrightarrow\quad\JC(104)\quad\Longleftrightarrow\quad\JC(107).
\]
\end{theorem}

\begin{corollary}\label{cor:107}
Let $(f,g)$ be a Jacobian pair in $\C[x,y]$. If
$\max\{\deg f,\deg g\}\le107$, then $\C[f,g]=\C[x,y]$.
\end{corollary}

\begin{proof}
Moh's theorem~\cite{Moh} gives $\JC(100)$.
Theorem~\ref{thm:main} then gives $\JC(107)$.
\end{proof}

\subsection*{Relation to earlier work}
Theorem~2.1 of the 2022 preprint of Guccione, Guccione,
Horruitiner and Valqui~\cite{G22} allows only $(72,108)$,
up to interchange, for a counterexample of degree less than $125$.
It thus implies Corollary~\ref{cor:107}. Our proof of
Theorem~\ref{thm:main} uses neither the results nor the reductions
of that preprint.

We prove both forward implications by hand using the regular-corner
theory of Valqui, Guccione and Guccione~\vgg. We derive the final
degree relation, a special case of \cite[Proposition~3.2]{G17},
directly from two edge directions without using the computer-generated
lists in \cite{G17}.

Guccione, Guccione and Valqui~\cite[Remark~3.31]{GGV} state
without a formal proof that, in our notation, $A=(10,25)$ forces
$C=(2,1)$. By \cite[Remark~3.23 and Proposition~3.26]{GGV},
$C=(a,b)$ is a last lower corner and must satisfy
$b\le(a-b-1)^2$, which excludes $(2,1)$.
Lemma~\ref{lem:shortlist} derives the implication
$A=(10,25)\Rightarrow C=(2,1)$ by hand. We retain this case in
Lemma~\ref{lem:ratio} to treat all four degree pairs by the same
argument.

Only the first proof of Proposition~\ref{prop:104} uses Heitmann's
gcd bound. The second, which we extend to degree $107$, uses the
fact that for a counterexample of minimal degree sum under a fixed
bound, the larger degree is a product of three integers each at
least three. Proposition~\ref{prop:edge} excludes $d=15$, and
Section~\ref{sec:exclusion} rules out the four remaining pairs.
References to \vgg\ follow the numbering in \arxiv{1401.1784v3}.

\subsection*{Three revisions to the 2025 proof}
\begin{enumerate}
\item \emph{The quantifier in the divisibility criterion.}
Abhyankar's criterion \cite[Theorem~(19.4)]{Abhyankar} concerns
divisibility for \emph{every} Jacobian pair. The formulation in
\cite[Theorem~3.1]{Nguyen} was applied to an individual pair.
Divisibility permits one cancellation when both degrees
exceed one. The resulting pair must still be treated. We justify this step by minimizing the sum of
the degrees under a fixed upper bound, including when the degrees
are equal.

\item \emph{The restriction on the gcd.}
The proof used \cite[Theorem~3.5]{Nguyen}, attributed
to \.{Z}o\l\k{a}dek~\cite{Zoladek}. Valqui, Guccione and Guccione
\cite[Introduction, p.~2]{VGG} point out a gap in the use of
\cite[Lemma~4.10]{Zoladek}. In both proofs we use
Lemma~\ref{lem:normalize}, which establishes the first assertion of
\cite[Corollary~7.9]{VGG} for the vertex that controls the
degrees of our chosen pair. A restriction on the global minimum
of the gcd alone would not justify excluding $d=2p$ for a prime $p$.

\item \emph{The last multiple of $26$.}
The positive multiples of $26$ below $104$ are $26,52,78$.
Thus the last case of \cite[Theorem~3.6]{Nguyen} must read
$(78,104)$ in place of $(84,104)$. Indeed,
$\gcd(78,104)=26$ and $\gcd(84,104)=4$. The pair $(84,105)$
in \cite[Proposition~3.7]{Nguyen} is correct.
\end{enumerate}

\section{Reduction under a fixed degree bound}\label{sec:reduction}

Suppose that $\JC(D)$ fails. A \emph{counterexample} is a Jacobian
pair which does not generate $\C[x,y]$. Among the counterexamples of
degree at most $D$, choose one minimizing $M+N$, where
\[
 M=\deg f,\qquad N=\deg g,\qquad M\le N.
\]
Put $d=\gcd(M,N)$, $M=md$ and $N=nd$. In particular,
$\gcd(m,n)=1$.

\begin{lemma}\label{lem:descent}
For the pair chosen above,
\[
 2\le m<n,\qquad d\mid N,\qquad d\le N/3.
\]
\end{lemma}

\begin{proof}
If one component is linear we can take it as the first coordinate
$x$. Then $g_y$ is constant and nonzero, which gives an inverse.
Thus $M,N>1$. Let $f_M,g_N$ denote the highest homogeneous parts.
Since $M+N-2>0$, the Jacobian condition gives $J(f_M,g_N)=0$.
Euler's identities imply
\[
 M f_M\,\nabla g_N=N g_N\,\nabla f_M.
\]
If $N=qM$, both partial derivatives of $g_N/f_M^q$ vanish, so
$g_N=c f_M^q$ for a constant $c\in\C^\times$. Put $g_1=g-cf^q$.
Then
\[
 J(f,g_1)=J(f,g),\qquad
 \C[f,g_1]=\C[f,g],\qquad \deg g_1<N .
\]
This contradicts the choice of $M+N$, since the maximum remains
at most $D$. This includes $q=1$. Thus $M<N$ and $M\nmid N$,
so $2\le m<n$ and $d=N/n\le N/3$.
\end{proof}

\subsection{The vertex that controls the original degrees}
We use the notation
\[
 L^{(l)}=\C[x^{1/l},x^{-1/l},y],\qquad L=\C[x,y].
\]
For a nonzero $P\in L^{(l)}$ and a direction $(\rho,\sigma)$,
$v_{\rho,\sigma}(P)$ is the maximum of $\rho i+\sigma j$ over
$(i,j)\in\supp P$. The sum of the terms attaining that weight is
$\ell_{\rho,\sigma}(P)$. For $\rho>0$, we write
$\st_{\rho,\sigma}(P)$ and $\en_{\rho,\sigma}(P)$ for the exponents
on this face with smallest and largest $y$-coordinate, respectively.
We use the same symbol $v_{\rho,\sigma}$ for the linear function
on exponent vectors.

Recall from \cite[Definition~4.3]{VGG} that, for coprime $m,n>1$,
an \emph{$(m,n)$-pair} in $L^{(l)}$ has constant nonzero Jacobian
and satisfies
\begin{equation}\label{eq:mnpair}
 \frac{v_{1,1}(P)}{v_{1,1}(Q)}
 =\frac{v_{1,0}(P)}{v_{1,0}(Q)}=\frac mn,\qquad
 v_{1,-1}\bigl(\en_{1,0}(P)\bigr)<0.
\end{equation}
It is \emph{standard} if it lies in $L^{(1)}$ and also satisfies
$v_{1,-1}(\st_{1,0}(P))<0$. We first obtain a standard
pair in the polynomial ring $L$.

\begin{lemma}\label{lem:normalize}
There is a standard $(m,n)$-pair $(P,Q)$ in $L$ with degrees
$M,N$ such that
\begin{equation}\label{eq:A}
 A=(u,v):=\frac1m\en_{1,0}(P),\qquad
 0<u<v,\qquad u+v=d,\qquad t:=\gcd(u,v)>2 .
\end{equation}
In particular, $d$ is a product of two integers each at least three.
\end{lemma}

\begin{proof}
The argument adapts the proof of \cite[Proposition~4.7]{VGG}
to the minimum in Lemma~\ref{lem:descent}. By the rectangular
reduction \cite[Corollary~10.2.21]{Essen}, used in
\cite[formula~(4.6)]{VGG}, there is a polynomial automorphism
$\varphi$ of the source for which $P_1=f\circ\varphi$ satisfies
\[
 (a,b)\in\supp P_1\subseteq[0,a]\times[0,b],\qquad 1\le a\le b.
\]
A linear component is impossible for a counterexample.
The corner is the unique exponent of maximal total degree.
By \cite[Theorem~2.6(4)]{VGG} it cannot lie on the diagonal,
so $a<b$.

Put $Q_1=g\circ\varphi$. We give the argument that the two
corners lie on the same ray. For any positive integer weights
$(i,j)$ the leading form of $P_1$ is a multiple of $x^ay^b$.
Since $ia+jb\ge i+j$ and $v_{i,j}(Q_1)>0$, the weight
$v_{i,j}(P_1)+v_{i,j}(Q_1)-i-j$ is positive. The Jacobian of
the two leading forms therefore vanishes. Each term $x^ky^h$
of the leading form of $Q_1$ must satisfy $ah-bk=0$, since
$J(x^ay^b,x^ky^h)=(ah-bk)x^{a+k-1}y^{b+h-1}$ and different
exponents cannot cancel. Thus every positive weight selects the same exponent
of $Q_1$, the farthest point of its support on this ray.
Taking weights $(i,1)$ and $(1,i)$ for large $i$ shows that
this exponent maximizes both coordinates.

Consequently the corners can be written $m'(u,v)$ and $n'(u,v)$
with $\gcd(m',n')=1$ and $u,v$ positive integers. Indeed, write
each corner as a multiple of the primitive lattice vector of
the ray and absorb the gcd of the two multipliers into that vector.
Let $R,S$ be the degrees of the components of $\varphi^{-1}$.
Under inverse substitution the corner monomial of $P_1$ has
degree $m'(uR+vS)$. Every other exponent is smaller in at least
one coordinate and no larger in the other. Since $R,S\ge1$,
only the corner can contribute to this degree. Applying the
same reasoning to $Q_1$ gives
\[
 M=m'(uR+vS),\qquad N=n'(uR+vS).
\]
Hence $m'=m$, $n'=n$ and $d=uR+vS$. The transformed degrees are
$m(u+v)$ and $n(u+v)$, both within the bound $D$. The pair is
still a counterexample, so
\[
 (m+n)d\le(m+n)(u+v)\le(m+n)d .
\]
It follows that $u+v=d$ and $R=S=1$.

Now \eqref{eq:mnpair} holds for $(P_1,Q_1)$, since the ratios
are $\frac{m(u+v)}{n(u+v)}$ and $\frac{mu}{nu}$, respectively, and
$m(u-v)<0$. Proposition~5.20 of \vgg\ gives a standard
$(m,n)$-pair $(P,Q)$ in $L$ preserving both total degrees
and $\en_{1,0}(P_1)$.

We now prove $t>2$ directly for this pair. Consider the
regular corners of \cite[Definition~5.5]{VGG}, recalled in
Section~\ref{sec:first} below. List them as $(A_i,\omega_i)$,
$0\le i\le k$, in order of increasing slope
$\sigma_i/\rho_i$ for $\omega_i=(\rho_i,\sigma_i)$.
By \cite[Remark~5.12]{VGG}, $A$ occurs among these corners.
In fact $A=A_k$. If its direction $\omega$ has negative slope,
$mA$ maximizes both $v_\omega$ and $v_{1,0}$. No other point of
the support can have the same first coordinate, since a smaller
second coordinate would give a larger $\omega$-weight.
Thus $mA$ is the unique maximizer for every direction strictly
between $\omega$ and $(1,0)$ and also for $(1,0)$.
If $\omega=(1,0)$, it is already the last direction.

By \cite[Proposition~5.19]{VGG} with $l=1$, we have $t>1$.
We claim that whenever $t$ is prime, including $t=2$, we have
$k=0$. Indeed, the first corner is of type~II.b by
\cite[Remark~6.3 and Theorem~7.6(1)]{VGG}. Suppose $k>0$.
Use the notation of \cite[Theorem~7.6]{VGG}. For each $i$,
let $d_i$ be maximal such that $\ell_{\omega_i}(P)$ is an
$(md_i)$th power in $L^{(1)}$, and write the auxiliary endpoint
as $(p_i/q_i)A_i$ with $\gcd(p_i,q_i)=1$. By part~(7),
$d_k\mid t$. By part~(3), $q_k\mid t$ since the auxiliary
endpoint at $A_k$ is integral. Part~(8) gives
\[
 q_0\nmid d_0,\qquad q_0\mid d_k,\qquad q_k\nmid q_0 .
\]
Thus $q_0>1$ and $q_0\mid t$. Primality forces $q_0=t$,
contrary to $q_k\nmid q_0$. This proves the claim.

Suppose now that $t=2$. Then $A=A_0$. Let
$(A,C,(\rho,\sigma))$ be the starting triple and put
$C=(u_0,v_0)$. By \cite[Proposition~6.4]{VGG}, the coordinates
of $C$ are integers satisfying $0\le v_0<u_0$, and
$\rho>-\sigma>0$. Moreover, the auxiliary endpoint $E$ is an
integral point strictly between $0$ and $A$. As $\gcd(u,v)=2$,
the only such point is $E=A/2$. By \cite[Theorem~2.6]{VGG},
$v_{\rho,\sigma}(E)=\rho+\sigma$.
The two endpoints $A$ and $C$ have the same weight, so
\[
 2(\rho+\sigma)=\rho u_0+\sigma v_0
 =\rho(u_0-v_0)+(\rho+\sigma)v_0 .
\]
If $v_0\ge1$, the right-hand side is at least
$\rho+(\rho+\sigma)>2(\rho+\sigma)$. Hence $v_0=0$ and
$0<u_0=2(\rho+\sigma)/\rho<2$, so $u_0=1$.
It follows that $\rho=-2\sigma$. Primitivity gives
$(\rho,\sigma)=(2,-1)$ and $v_{2,-1}(A_0)=2$.

For this weight we give the argument directly, using the
substitution from the proof of \cite[Proposition~6.9]{VGG}. Define
$\Psi\colon L\longrightarrow L^{(1)}$ by
\[
 \Psi(x)=x^2y,\qquad \Psi(y)=x^{-1}.
\]
The Jacobian of the substitution is $1$, so
$(P^*,Q^*):=(\Psi(P),\Psi(Q))$ has the same constant Jacobian
as $(P,Q)$. The map $(i,j)\mapsto(2i-j,i)$ on exponents is injective.
On the face $2i-j=\mathrm{const.}$, the largest $i$ corresponds
to the largest $j$. Thus $\en_{1,0}(P^*)=m(2,u)$.
By \cite[Corollary~5.7]{VGG}, $\en_{2,-1}(Q)=nA$.
Both $mA$ and $nA$ maximize the first coordinate in their respective
supports, since $v_{1,0}(P)=mu$ and \eqref{eq:mnpair} gives
$v_{1,0}(Q)=nu$. Thus they maximize the weight
$(3,-1)=(2,-1)+(1,0)$ as well. It follows that
\[
 \begin{aligned}
 v_{1,0}(P^*)&=2m, & v_{1,0}(Q^*)&=2n,\\
 v_{1,1}(P^*)&=v_{3,-1}(P)=m(2+u), &
 v_{1,1}(Q^*)&=v_{3,-1}(Q)=n(2+u).
 \end{aligned}
\]
By \cite[Proposition~6.4(2)]{VGG}, $u>2$. Hence
$v_{1,-1}(\en_{1,0}(P^*))=m(2-u)<0$, so $(P^*,Q^*)$ is an
$(m,n)$-pair in $L^{(1)}$.

By \cite[Proposition~5.20]{VGG} there is a standard pair
$(\widehat P,\widehat Q)$ in $L^{(1)}$ with
$\en_{1,0}(\widehat P)=m(2,u)$. Let
$\widehat A_0=(\widehat u,\widehat v)$ be its primitive corner.
Since $m\widehat A_0\in\supp\widehat P$, we have
$m\widehat u\le v_{1,0}(\widehat P)=2m$. But
\cite[Proposition~6.4(2)]{VGG}, applied to this standard pair,
gives $2\le\widehat f_1<\widehat u$, where $\widehat f_1$ is
the first coordinate of its auxiliary endpoint. This contradicts
$\widehat u\le2$.

Thus $t\ge3$. Writing $u=t\alpha$ and $v=t\beta$, we have
$0<\alpha<\beta$ and $d=t(\alpha+\beta)$, with both factors
at least three.
\end{proof}

\begin{remark}
Let $B$ be the least gcd over all counterexamples, as in \vgg.
The assertion $B\ne2p$ alone does not exclude $d=2p>B$.
Lemma~\ref{lem:normalize} excludes $d=2p$ for the selected pair
by applying a restriction to its own vertex $A$.
\end{remark}

\subsection{From degree 100 to degree 104}

\begin{proposition}[Revisiting {\cite[Theorem~3.6]{Nguyen}}]
\label{prop:104}
If $\JC(100)$ holds, then $\JC(104)$ holds.
\end{proposition}

\begin{proof}[First proof, using Heitmann's bound]
Assume $\JC(100)$ and suppose that $\JC(104)$ fails.
Choose a counterexample as in Lemma~\ref{lem:descent} with $D=104$.
By $\JC(100)$, we have $101\le N\le104$.
By Heitmann's theorem~\cite{Heitmann},
also proved in \cite[Corollary~6.6]{VGG}, we have $d\ge16$.
Together with Lemma~\ref{lem:descent} this gives $16\le d\le N/3$.
The primes $101$ and $103$ admit no divisor in $[16,N/3]$. For the two
remaining values the divisors in that interval are
\[
 \begin{array}{c|c}
 N&d\\ \hline
 102=2\cdot3\cdot17&17,\ 34\\
 104=2^3\cdot13&26
 \end{array}
\]
By Lemma~\ref{lem:normalize}, $d$ is composite, so $17$ is
excluded. If $d=34$ then $n=3$ and $m=2$. If $d=26$ then
$n=4$ and $m=3$ by coprimality. This leaves $(68,102)$ and
$(78,104)$. Their gcds $2\cdot17$ and $2\cdot13$ both contradict
the factorization in Lemma~\ref{lem:normalize}.
\end{proof}

\begin{proof}[Second proof, without Heitmann's bound]
Again assume $\JC(100)$ and suppose that $\JC(104)$ fails.
Choose a counterexample minimizing $M+N$ under the bound $104$.
Since $\JC(100)$ holds, we have
$101\le N\le104$. Lemmas~\ref{lem:descent} and~\ref{lem:normalize}
give the factorization
\begin{equation}\label{eq:three}
 N=nd=nt(\alpha+\beta),\qquad
 n\ge3,\quad t\ge3,\quad \alpha+\beta\ge3,
\end{equation}
where $\alpha=u/t$ and $\beta=v/t$.
The primes $101$ and $103$ admit no such factorization.
Since $102=2\cdot3\cdot17$ has exactly three prime factors, one
of the three factors would have to be $2$. Finally, if
$N=104=2^3\cdot13$, the two factors not divisible by $13$
would each be powers of two at least four. Their product would
be at least $16$, although it must divide $8$.
This proves $\JC(104)$.
\end{proof}

\subsection{Reduction to degree 105}

\begin{lemma}\label{lem:105}
Assume that $\JC(104)$ holds and $\JC(107)$ fails.
Then any counterexample minimizing $M+N$ under the bound $107$
satisfies
\[
 N=105,\qquad d\in\{15,21,35\}.
\]
Moreover, $n,t,\alpha+\beta$ are $3,5,7$ in some order.
\end{lemma}

\begin{proof}
By $\JC(104)$, we have $105\le N\le107$. Lemmas~\ref{lem:descent} and~\ref{lem:normalize}
with $D=107$ give \eqref{eq:three}, which rules out $106=2\cdot53$
and the prime $107$. Since $105=3\cdot5\cdot7$, the three factors
in \eqref{eq:three} must be these three primes in some order.
Thus $d=105/n$ is $15$, $21$ or $35$.
\end{proof}

Heitmann's bound $d\ge16$, used in the first proof of
Proposition~\ref{prop:104}, would exclude $d=15$ immediately.
We prove $\JC(104)\Rightarrow\JC(107)$ without invoking this bound.
Proposition~\ref{prop:edge} gives a restriction on the direction
of the first edge of the Newton polygon. It rules out $d=15$ and
determines the possible first edges for $d=21$ and $d=35$.

\section{The first edge of a standard pair}\label{sec:first}

For a counterexample as in Lemma~\ref{lem:105}, let $(P,Q)$ be
the standard polynomial pair of Lemma~\ref{lem:normalize}.
In all three cases $d=15,21,35$, the integer $t=\gcd(u,v)$ in
\eqref{eq:A} is prime. We first identify the vertex $A$ in
\eqref{eq:A} with the primitive corner of $(P,Q)$.

\subsection{Identification of the corner}
In the terminology of \cite[Definition~5.5]{VGG}, a regular
corner of an $(m,n)$-pair in $L^{(l)}$ consists of an edge direction
$(\rho,\sigma)$ of the first polynomial, with $\rho>0$ and
$-\rho<\sigma\le0$, and a point
\[
 B=(a/l,b)=\frac1m\en_{\rho,\sigma}(P),\qquad
 a,b\in\Z,\quad b\ge1,\quad b>a/l .
\]
Here and below directions are primitive integer vectors.
By \cite[Corollary~5.7]{VGG}, the second polynomial has an edge
in the same direction with endpoint $nB$, and both weights are
positive. A corner has type~I when the Jacobian of the two
leading forms is nonzero.

For a standard polynomial pair, list the regular corners as
$(A_i,(\rho_i,\sigma_i))$, $0\le i\le k$, in increasing order
of $\sigma_i/\rho_i$. In the terminology of
\cite[Definition~6.2]{VGG}, $A_0$ is the \emph{primitive corner}.
This refers to its position in the sequence. The coordinates
of $A_0$ may have a common factor.

\begin{lemma}\label{lem:first}
If $t=\gcd(u,v)$ is prime, then $k=0$, $A=A_0$ and the unique
regular corner is of type~\textup{II.b}.
\end{lemma}

\begin{proof}
In the proof of Lemma~\ref{lem:normalize} we showed that
$A=A_k$ and that $k=0$ whenever $t$ is prime. Thus $A=A_0$.
The assertion about the type follows from
\cite[Remark~6.3 and Theorem~7.6(1)]{VGG}.
\end{proof}

\subsection{The starting triple and a root multiplicity}
For the rest of this subsection let $(P,Q)$ be any standard
polynomial $(m,n)$-pair. Write $(A,C,(\rho,\sigma))$ for its
starting triple as in \cite[Definition~6.2]{VGG}. Thus
\[
 A=(u,v)=\frac1m\en_{\rho,\sigma}(P),\qquad
 C=(u_0,v_0)=\frac1m\st_{\rho,\sigma}(P).
\]
By \cite[Proposition~6.4]{VGG}, $A$ and $C$ are integral and
\begin{equation}\label{eq:bounds}
 0\le v_0<u_0<u<v .
\end{equation}
Put $t=\gcd(u,v)$ and write $(u,v)=t(\alpha,\beta)$, where
$\gcd(\alpha,\beta)=1$ and $0<\alpha<\beta$. The endpoint
$E=(e_1,e_2)$ of the auxiliary polynomial of
\cite[Theorem~2.6 and Proposition~6.4]{VGG} is an integral
point strictly between $0$ and $A$. Consequently, for an
integer $j$ we have
\begin{equation}\label{eq:aux}
 E=j(\alpha,\beta),\qquad 1\le j<t,\qquad j\alpha\ge2.
\end{equation}
The direction is determined by $E-(1,1)$. More precisely,
\begin{equation}\label{eq:direction}
 \Delta=\gcd(j\alpha-1,j\beta-1),\qquad
 (\rho,\sigma)=
 \left(\frac{j\beta-1}{\Delta},\frac{1-j\alpha}{\Delta}\right).
\end{equation}
In particular $\rho>-\sigma>0$. Since the direction is primitive,
the lattice length $h$ of the segment $CA$ satisfies
\begin{equation}\label{eq:length}
 C=(u+h\sigma,v-h\rho),\qquad
 \frac{t\Delta}{j}<h\le\frac{t\beta}{\rho}.
\end{equation}
Indeed, $v_0<u_0$ gives $v-u<h(\rho+\sigma)$, and
$v_0\ge0$ gives the upper bound. Put
\begin{equation}\label{eq:weight}
 T=\rho u+\sigma v=\frac{t(\beta-\alpha)}{\Delta},
 \qquad \rho+\sigma=\frac{j(\beta-\alpha)}{\Delta}.
\end{equation}

We verify the nonzero-root assertion of \cite[Proposition~5.16]{VGG}.
Put $\omega=(\rho,\sigma)$. For the following calculation we
regard $P,Q$ as elements of
$L^{(\rho)}=\C[x^{1/\rho},x^{-1/\rho},y]$. The inclusion
preserves the supports, the weights and the regular corner
$(A,\omega)$. We continue to compute the Jacobian with respect to
$x,y$, extending $\partial_x$ by
$\partial_x(x^{1/\rho})=x^{1/\rho-1}/\rho$.
Thus $(P,Q)$ is still an $(m,n)$-pair in this ring.
Set $z=x^{-\sigma/\rho}y$ and let $U$ be the auxiliary
polynomial with endpoint $E$ in \eqref{eq:aux}. By homogeneity,
\[
 \ell_\omega(P)=x^{mT/\rho}p(z),\qquad
 U=x^{(\rho+\sigma)/\rho}a(z),\qquad p,a\in\C[z].
\]
The endpoints $mA$ and $E$ give $\deg p=mv$ and $\deg a=j\beta$.
Substituting $z_x=-\sigma z/(\rho x)$ and $z_y=x^{-\sigma/\rho}$
in the identity $J(U,\ell_\omega(P))=\ell_\omega(P)$ of
\cite[Theorem~2.6]{VGG} gives
\[
 (\rho+\sigma)a p'-mT a'p=\rho p .
\]
Let $\xi$ be a root of $p$ of multiplicity $s$. If $a(\xi)\ne0$,
then $ap'$ has order $s-1$ at $\xi$ in characteristic zero,
whereas $a'p$ and $p$ have order at least $s$. This contradicts
the identity since $\rho+\sigma>0$. Thus every root of $p$ is a root of $a$.

Since $p$ has at most $j\beta$ distinct roots, some root $\lambda$
has multiplicity $m_\lambda\ge mv/(j\beta)=mt/j=mT/(\rho+\sigma)$
by \eqref{eq:weight}. The initial exponent $mC$ gives
$\operatorname{ord}_0p=mv_0$. By \eqref{eq:bounds},
\[
 T-(\rho+\sigma)v_0=\rho(u_0-v_0)>0,\qquad
 \operatorname{ord}_0p<\frac{mT}{\rho+\sigma}\le m_\lambda .
\]
Hence $\lambda\ne0$ even when $p(0)=0$.

The starting corner is of type~II.b by \cite[Remark~6.3]{VGG}.
Hence the two leading forms have zero Jacobian and $p$ has at
least two distinct roots.

We first prove $m\mid m_\lambda$ directly from the vanishing
of this Jacobian. By \cite[Corollary~5.7]{VGG},
$\en_\omega(Q)=nA$, so $v_\omega(Q)=nT$ and
$\ell_\omega(Q)=x^{nT/\rho}q(z)$ for some nonzero $q\in\C[z]$.
Using the same derivatives of $z$ as above, we obtain
\[
 0=J(\ell_\omega(P),\ell_\omega(Q))
   =\frac{T}{\rho}\,x^{((m+n)T-\rho-\sigma)/\rho}
     \bigl(mpq'-np'q\bigr).
\]
Since $T>0$, we obtain
\[
 mpq'-np'q=0.
\]
Put $n_\lambda=\operatorname{ord}_\lambda q\ge0$ and write
\[
 p=(z-\lambda)^{m_\lambda}\widehat p,\qquad
 q=(z-\lambda)^{n_\lambda}\widehat q,
\]
where $\widehat p,\widehat q\in\C[z]$ and
$\widehat p(\lambda)\widehat q(\lambda)\ne0$.
Substituting these expressions into the preceding identity
and cancelling the common factor
$(z-\lambda)^{m_\lambda+n_\lambda-1}$, we obtain
\[
 (mn_\lambda-nm_\lambda)\widehat p\,\widehat q
 +(z-\lambda)
 \bigl(m\widehat p\,\widehat q'
       -n\widehat p'\,\widehat q\bigr)=0.
\]
Evaluating at $z=\lambda$ yields
\[
 mn_\lambda=nm_\lambda.
\]
Since $\gcd(m,n)=1$, it follows that $m\mid m_\lambda$.

We now apply \cite[Proposition~5.18]{VGG} in $L^{(\rho)}$.
To distinguish the parameters $a,b,k$ of that
proposition from our notation, write them as $a_*,b_*,k_*$ and take
\[
 l=l'=\rho,\qquad (a_*,b_*)=(\rho u,v),\qquad k_*=mT .
\]
Then $l'=\operatorname{lcm}(l,\rho)$, $A=(a_*/l,b_*)$ and
$\ell_\omega(P)=x^{k_*/l}p(z)$ with $k_*\in\Z$.
The required multiplicity bound \cite[(5.9)]{VGG} follows from
\[
 \frac{m}{l}\,\frac{a_*\rho+b_*l\sigma}{\rho+\sigma}
 =\frac{m(\rho u+\sigma v)}{\rho+\sigma}
 =\frac{mT}{\rho+\sigma}\le m_\lambda .
\]
Let $\varphi$ fix $x^{1/\rho}$ and send $y$ to
$y+\lambda x^{\sigma/\rho}$.
By \cite[Proposition~5.18(2) and~(4)]{VGG},
$(\varphi(P),\varphi(Q))$ is an $(m,n)$-pair in $L^{(\rho)}$
with a regular corner at
\begin{equation}\label{eq:new}
 A^{(1)}=(c/\rho,\gamma),\qquad
 \gamma=m_\lambda/m\in\N,\qquad
 c=T-\sigma\gamma,\qquad 1\le\gamma\le h .
\end{equation}
Indeed, $\varphi(z)=z+\lambda$, so the smallest $y$-exponent
of $x^{mT/\rho}p(z+\lambda)$ is $m_\lambda$. The corresponding
$x$-exponent is $(mT-\sigma m_\lambda)/\rho$. Dividing both
exponents by $m$ gives $A^{(1)}$. The upper bound follows from
\cite[Proposition~6.4(9)]{VGG}, since $(v-v_0)/\rho=h$.

For $A^{(1)}$ we need the strict inequality of
\cite[Proposition~7.8(2)]{VGG}, which by \eqref{eq:new} takes the form
\begin{equation}\label{eq:strict}
 (\rho+\sigma-1)\gamma>T .
\end{equation}
For prime $t$, Proposition~\ref{prop:edge} verifies the power condition
in $L^{(\rho)}$ and proves \eqref{eq:strict} directly.

\section{A restriction on the direction of the first edge}
\label{sec:edge}

\begin{proposition}\label{prop:edge}
Let $(P,Q)$ be a standard polynomial $(m,n)$-pair with
starting triple $(A,C,(\rho,\sigma))$. Write $A=(u,v)$.
Suppose that $t=\gcd(u,v)$ is prime. Then
\[
 \gcd(t,h)=1,\qquad \Delta>1,\qquad \Delta\mid(\beta-\alpha).
\]
If $\ell_{\rho,\sigma}(P)=\eta H^e$ with $\eta\in\C^\times$,
$H\in L^{(\rho)}$ and $e$ a positive integer, then $e\mid m$.
The multiplicity $\gamma$ in \eqref{eq:new} also satisfies
\eqref{eq:strict}, namely $(\rho+\sigma-1)\gamma>T$.
\end{proposition}

\begin{proof}
\emph{The length of the edge.}
Suppose that $h=tw$ for a positive integer $w$.
By \eqref{eq:length}, $jw>\Delta$ and $w\rho\le\beta$.
The first inequality gives $jw-\Delta\ge1$. Substituting
$\rho=(j\beta-1)/\Delta$ in the second gives
\[
 w\ge\beta(jw-\Delta)\ge\beta.
\]
But $\rho\ge2$, so $w\le\beta/\rho<\beta$. This contradiction
proves $t\nmid h$. Since $t$ is prime, $\gcd(t,h)=1$.

\smallskip
\noindent\emph{Powers after adjoining $x^{1/\rho}$.}
Suppose $\ell_{\rho,\sigma}(P)=\eta H^e$ with
$\eta\in\C^\times$, $H\in L^{(\rho)}$ and $e\ge1$.
The degree in $y$ is $mv$, and the coefficient of $y^{mv}$
is a nonzero scalar times $x^{mu}$. Comparing degrees in $y$
and taking the order at $x^{1/\rho}=0$ of this leading
coefficient gives
\[
 e\mid mv,\qquad e\mid \rho mu.
\]
As $\rho\mid j\beta-1$, we have $\gcd(\rho,\beta)=1$.
Thus $\gcd(v,\rho u)=t$ and $e\mid mt$.

We obtain a second divisibility from the lattice points on the
face. Its endpoints are $mC$ and $mA$, and its primitive step
is $(-\sigma,\rho)$. Hence
\begin{equation}\label{eq:factor}
 \ell_{\rho,\sigma}(P)
 =x^{mu_0}y^{mv_0}F(x^{-\sigma}y^\rho),
 \qquad F\in\C[Z],\quad F(0)\ne0,\quad \deg F=mh .
\end{equation}
Work over an algebraic closure of $\C(x^{1/\rho})$. Each root
$\xi$ of $F$ is nonzero. The polynomial $x^{-\sigma}y^\rho-\xi$
has $\rho$ distinct nonzero roots, each of which occurs in
\eqref{eq:factor} with the multiplicity of $\xi$ in $F$.
Since \eqref{eq:factor} is a scalar times an $e$th power, $e$
divides each of these multiplicities. Summing over the distinct
roots of $F$ gives $e\mid mh$. We conclude that
\[
 e\mid\gcd(mt,mh)=m .
\]

\smallskip
\noindent\emph{The strict inequality \eqref{eq:strict}.}
Put $\omega=(\rho,\sigma)$ and $B=A^{(1)}=(c/\rho,\gamma)$.
By \cite[Proposition~5.18(4)]{VGG}, the translated pair
$(\widetilde P,\widetilde Q)=(\varphi(P),\varphi(Q))$ has
regular corners $(B,\omega')$ and $(A,\omega)$, where
$\omega'<\omega$ in order of increasing slope.
Both $y$ and $x^{\sigma/\rho}$ have $\omega$-weight $\sigma$.
Thus $\varphi$ preserves the $\omega$-grading, so
$\ell_\omega(\widetilde P)=\varphi(\ell_\omega(P))$.
Applying $\varphi^{-1}$ to any expression of
$\ell_\omega(\widetilde P)$ as an $e$th power in $L^{(\rho)}$
gives such an expression for $\ell_\omega(P)$. Hence $e\mid m$.

Index the regular corners of the translated pair starting at
zero. The index $i$ of $(A,\omega)$ satisfies $i\ge1$ since
$\omega'<\omega$. By \cite[Theorem~7.6(2)]{VGG} there is a
largest integer $d_i\ge1$ such that
$\ell_\omega(\widetilde P)=R^{md_i}$ for some
$\omega$-homogeneous $R\in L^{(\rho)}$. Taking $e=md_i$
gives $md_i\mid m$, so $d_i=1$. Write $\Omega(d)$ for the
number of prime factors of $d$ counted with multiplicity.
By \cite[Theorem~7.6(7)]{VGG},
\[
 0=\Omega(d_i)\ge i-1 .
\]
Thus $i=1$. It follows that $(B,\omega')$ has index zero.
If this corner were of type~II, \cite[Theorem~7.6(8)]{VGG}
would give $\Omega(d_1)\ge1$, contradicting $d_1=1$.

Suppose the corner at $B$ is of type~III in the classification
following \cite[Remark~5.8]{VGG}. Write its direction as $(r,s)$,
so $s/r<\sigma/\rho$. In this case the $(r,s)$-leading forms
have zero Jacobian, and the univariate polynomial in
$x^{-s/r}y$ associated with the first form has a single
distinct root $\mu\ne0$. By \cite[Proposition~5.17(1)--(3)]{VGG},
$r\mid\rho$ and the translation $y\mapsto y+\mu x^{s/r}$
gives another $(m,n)$-pair in $L^{(\rho)}$ with a regular corner
at the same point $B$ in a strictly smaller direction. Since
\[
 v_\omega(x^{s/r})=\rho s/r<\sigma=v_\omega(y),
\]
every new term has smaller $\omega$-weight than the monomial
from which it arises. Both $\omega$-leading forms are unchanged.
Thus $(A,\omega)$ persists with the same power bound.
The index argument applies again, so the corner at $B$ still
has index zero and cannot be of type~II.

Each type~III step strictly decreases the slope. Only finitely
many primitive directions $(r,s)$ satisfy $r\mid\rho$, $r>0$
and $-r<s\le0$. We must therefore reach type~I at $B$ in
the same ring. The point is still $B=(c/\rho,\gamma)$, even
though the pair and the direction may have changed.
By \cite[Proposition~5.13]{VGG} with $l=\rho$,
$a=c$ and $b=\gamma$,
\[
 1<\rho-\frac{c}{\gamma}
   =\rho+\sigma-\frac{T}{\gamma}.
\]
Multiplying by $\gamma>0$ gives $(\rho+\sigma-1)\gamma>T$,
as required.

\smallskip
\noindent\emph{The auxiliary endpoint.}
Assume $\Delta=1$. By \eqref{eq:weight} and \eqref{eq:strict},
\[
 (\beta-\alpha)(j\gamma-t)>\gamma .
\]
In particular, $j\gamma-t>0$. On the other hand,
$\gamma\le h\le t\beta/(j\beta-1)$ by
\eqref{eq:new} and \eqref{eq:length}, so
\[
 \beta(j\gamma-t)\le\gamma.
\]
These inequalities contradict $0<\beta-\alpha<\beta$.
Finally, $\Delta$ divides
$\alpha(j\beta-1)-\beta(j\alpha-1)=\beta-\alpha$.
\end{proof}

The multiplicity argument in \eqref{eq:factor} also occurs in
\cite[Remark~7.7 and proof of Proposition~7.8(3)]{VGG}.
Combining $e\mid mt$ and $e\mid mh$ avoids a case analysis
of the initial exponents $mC$.

\subsection*{Excluding the case \texorpdfstring{$d=15$}{d = 15}}

\begin{proposition}\label{prop:four}
Assume $\JC(104)$. Then $\JC(107)$ holds if and only if the
two-dimensional complex Jacobian conjecture holds for every
Jacobian pair $(f,g)$ satisfying
\[
 (\deg f,\deg g)\in
 \{(42,105),(63,105),(70,105),(84,105)\}.
\]
\end{proposition}

\begin{proof}
Necessity is immediate. Conversely, suppose that $\JC(107)$
fails. Choose a counterexample as in Lemma~\ref{lem:105}.
Then $N=105$, $d\in\{15,21,35\}$ and $t$ is prime.
By Lemmas~\ref{lem:normalize} and~\ref{lem:first}, the starting
triple of its standard pair satisfies
\[
 d=u+v=t(\alpha+\beta).
\]
Proposition~\ref{prop:edge} gives $1<\Delta\mid\beta-\alpha$.

Suppose $d=15$. Then $n=7$ and $m$ could be any of
$2,3,4,5,6$ by Lemma~\ref{lem:descent}. We exclude all five
possibilities at once. Since $t$ is $3$ or $5$ and
$0<\alpha<\beta$, we have
\[
 (t,\alpha,\beta)\in\{(3,1,4),(3,2,3),(5,1,2)\}.
\]
The last two have $\beta-\alpha=1$, which is impossible.
In the first case, $j\alpha\ge2$ and $j<t$ in \eqref{eq:aux}
force $j=2$. But then \eqref{eq:direction} gives
$\Delta=\gcd(1,7)=1$, again a contradiction.

Thus $d=21$ or $35$. The conditions $2\le m<n=105/d$ and
$\gcd(m,n)=1$ give
\begin{equation}\label{eq:degrees}
\begin{array}{c|c|c|c}
d & n & m & M=md\\ \hline
21&5&2,3,4&42,63,84\\
35&3&2&70
\end{array}
\end{equation}
The selected counterexample therefore belongs to the list.
This proves sufficiency and extends the reduction of
\cite[Proposition~3.7]{Nguyen}.
\end{proof}

\section{Exclusion of the four degree pairs by hand}\label{sec:exclusion}

For the next two lemmas, assume that $\JC(104)$ holds and
$\JC(107)$ fails. Fix a counterexample as in Lemma~\ref{lem:105}
and consider the degree pairs in \eqref{eq:degrees}.
First we determine the possible first edges using
Proposition~\ref{prop:edge}. Then we recover the degree ratio
from a corner of type~I.

\subsection{From nine vertices to one direction}

\begin{lemma}\label{lem:shortlist}
The only remaining possibilities for the starting triple and
the multiplicity in \eqref{eq:new} are
\[
\begin{array}{ccccccc}
\toprule
 d&t&A&C&(\rho,\sigma)& h&\gamma\\
\midrule
21&3&(6,15)&(1,0)&(3,-1)&5&4,5\\
35&5&(10,25)&(2,1)&(3,-1)&8&6,7,8\\
\bottomrule
\end{array}
\]
In both cases $T=t$ and $c=t+\gamma$.
\end{lemma}

\newpage
\begin{proof}
By Lemma~\ref{lem:105} and the proof of Proposition~\ref{prop:four},
the possibilities for $(d,t)$ are $(21,3),(21,7),(35,5),(35,7)$.
Splitting $d/t$ into two positive summands $\alpha<\beta$ gives
all nine vertices below.
\[
\begin{array}{ccccc}
\toprule
d&t&(\alpha,\beta)&A&\beta-\alpha\\
\midrule
21&3&(1,6)&(3,18)&5\\
21&3&(2,5)&(6,15)&3\\
21&3&(3,4)&(9,12)&1\\
21&7&(1,2)&(7,14)&1\\
\midrule
35&5&(1,6)&(5,30)&5\\
35&5&(2,5)&(10,25)&3\\
35&5&(3,4)&(15,20)&1\\
35&7&(1,4)&(7,28)&3\\
35&7&(2,3)&(14,21)&1\\
\bottomrule
\end{array}
\]
By Proposition~\ref{prop:edge}, $1<\Delta\mid\beta-\alpha$.
This excludes the four rows with $\beta-\alpha=1$.
For $(\alpha,\beta)=(1,6)$ it forces $\Delta=5$.
Yet \eqref{eq:aux} and \eqref{eq:direction} give
\[
 \Delta\mid j-1,\qquad 1\le j-1\le t-2\le3,
\]
since $t=3$ or $5$. This excludes $(3,18)$ and $(5,30)$.
In the three remaining rows $\Delta=3$.

If $(\alpha,\beta)=(1,4)$, then $t=7$. By
\eqref{eq:aux}--\eqref{eq:direction}, $2\le j<7$ and
$3\mid j-1$, so $j=4$. Hence $(\rho,\sigma)=(5,-1)$.
The interval in \eqref{eq:length} becomes
\[
 \frac{21}{4}<h\le\frac{28}{5},
\]
which contains no integer.

It remains to consider $(\alpha,\beta)=(2,5)$ with $t=3$ or
$5$. Now $3\mid 2j-1$ and $1\le j<t$, so $j=2$ in both
cases. Thus $E=(4,10)$, $(\rho,\sigma)=(3,-1)$ and $T=t$.
The bounds
\[
 \frac{3t}{2}<h\le\frac{5t}{3}
\]
give $h=5$ for $t=3$ and $h=8$ for $t=5$. Substitution into
$C=(2t-h,5t-3h)$ gives the two endpoints in the statement.
Finally, \eqref{eq:strict} becomes $\gamma>t$, while
\eqref{eq:new} gives $\gamma\le h$ and $c=t+\gamma$.
\end{proof}

\subsection{Two parallel edges determine the multiplicity}

We now use a corner of type~I at the point $B$ of
\eqref{eq:new}. Its direction may change when we pass to a new pair.

\begin{lemma}\label{lem:ratio}
In either row of Lemma~\ref{lem:shortlist}, the multiplicity
$\gamma$ must satisfy
\begin{equation}\label{eq:ratio}
 \gamma=\frac{nt-1}{n-m}.
\end{equation}
\end{lemma}

\begin{proof}
In both rows $t<\gamma<2t$ and $t$ is prime. Hence
\[
 \gcd(c,\gamma)=\gcd(t,\gamma)=1,\qquad
 1<3-\frac c\gamma=2-\frac t\gamma<2 .
\]
By \eqref{eq:new}, the point $B=(c/3,\gamma)$ belongs to a
regular corner in $L^{(3)}$. By \cite[Proposition~5.19]{VGG},
the same point occurs at a corner of type~I or~II for a
possibly different $(m,n)$-pair $(P',Q')$ in $L^{(3)}$.
Type~II would require $\gcd(c,\gamma)>1$. Thus the corner
is of type~I. The ambient denominator remains $3$ even when
$3\mid c$.

\newpage
Let $(R,S)$ be its direction and put $H=Rc/3+S\gamma$.
Here $R>0$ and $-R<S\le0$. By \cite[Corollary~5.7]{VGG},
the terminal exponents are $mB,nB$, and $H>0$.
By \cite[Proposition~1.13]{VGG}, the nonzero Jacobian of the
leading forms equals the leading form of the constant
$J(P',Q')$. Comparing weights gives
\begin{equation}\label{eq:sumweights}
 (m+n)H=R+S .
\end{equation}

If the two initial exponent vectors are linearly dependent,
\cite[Proposition~5.13(a)]{VGG} gives the initial exponent
of $P'$ as $m(k/3,0)$ for an integer $k$. Then $H=kR/3>0$,
so $k\ge1$. This would imply
$(m+n)H\ge5R/3>R+S$, contrary to \eqref{eq:sumweights}.

In the other case, \cite[Proposition~5.13(b)]{VGG} gives the
initial exponents
\[
 (k/3,0),\qquad(1-k/3,1),\qquad
 1\le k<3-c/\gamma<2.
\]
Thus $k=1$. Let $r$ be the multiplier of $B$ for the edge
starting at $(1/3,0)$, and let $s$ be the other multiplier.
Then $\{r,s\}=\{m,n\}$. The two displacement vectors have
the same normal $(R,S)$. Multiplying the first column of
their determinant by $3$ yields
\[
 0=\begin{vmatrix}
      rc-1&r\gamma\\
      sc-2&s\gamma-1
    \end{vmatrix}
  =1-rc+(2r-s)\gamma .
\]
Substituting $c=t+\gamma$ gives
\[
 (r-s)\gamma=rt-1>0 .
\]
It follows that $r=n$ and $s=m$, proving \eqref{eq:ratio}.
\end{proof}

\begin{remark}
The determinant computation specializes
\cite[Proposition~3.2, equations~(3.17)--(3.18)]{G17} to
$l=3$ and $k=1$. For $t=3$, the values $\gamma=4,5$
give $n=4m-1$ and $2n=5m-1$, respectively. These recover
families F7 and F8 of \cite[p.~25]{G17}. The calculation
above derives the required relations without using that list.
\end{remark}

\begin{proof}[Proof of Theorem~\ref{thm:main}]
The implications $\JC(107)\Rightarrow\JC(104)\Rightarrow\JC(100)$
follow by restriction. The second proof of Proposition~\ref{prop:104}
gives $\JC(100)\Rightarrow\JC(104)$ without Heitmann's bound.
It remains to prove $\JC(104)\Rightarrow\JC(107)$.

Assume that $\JC(104)$ holds and $\JC(107)$ fails. Choose a
counterexample of minimal degree sum under the bound $107$.
Lemma~\ref{lem:105} and
the proof of Proposition~\ref{prop:four} give \eqref{eq:degrees}. Lemmas~\ref{lem:normalize}
and~\ref{lem:first} place its standard pair under the hypotheses
of Proposition~\ref{prop:edge}. By Lemma~\ref{lem:shortlist},
$d=7t$. Hence $105=nd=7nt$, so $nt-1=14$ in every case.
The two requirements on $\gamma$ now read
\[
\begin{array}{ccccc}
\toprule
(M,N)&(m,n)&t&\text{Allowed }\gamma&
             \text{Required }\gamma=14/(n-m)\\
\midrule
(42,105)&(2,5)&3&4,5&14/3\\
(63,105)&(3,5)&3&4,5&7\\
(70,105)&(2,3)&5&6,7,8&14\\
(84,105)&(4,5)&3&4,5&14\\
\bottomrule
\end{array}
\]
In the first row the required value is not integral. In each
of the other three rows it exceeds the lattice length $h$
of the normalized segment $CA$. Thus none of the four degree pairs can
occur for the chosen counterexample. This contradiction proves
$\JC(107)$.
\end{proof}

\begin{corollary}\label{cor:no-pairs}
No Jacobian pair in $\C[x,y]$ has one of the four degree pairs
in Proposition~\ref{prop:four}.
\end{corollary}

\begin{proof}[First proof]
Corollary~\ref{cor:107} would make any such pair a polynomial
automorphism. For a polynomial automorphism of the plane, one
component degree divides the other
\cite[Corollary~5.1.6(a)]{Essen}. None of $42,63,70,84$ divides
$105$.
\end{proof}

\begin{proof}[Second proof, using only $\JC(84)$ as a degree bound]
Suppose that a Jacobian pair $(f,g)$ has one of the four degree
pairs in the statement. Since $M=\deg f$ does not divide
$N=\deg g=105$, \cite[Corollary~5.1.6(a)]{Essen} shows that
$(f,g)$ is a counterexample. Write $M=md$ and $N=nd$ with
$d=\gcd(M,N)$. Directly from the four pairs we get
\[
 (d,m,n)\in\{(21,2,5),(21,3,5),(21,4,5),(35,2,3)\}.
\]

We apply the rectangular reduction in the proof of
Lemma~\ref{lem:normalize} without assuming minimality of $M+N$.
The argument with positive weights and inverse substitution gives
corners $mA,nA$ with $A=(u,v)$, $0<u<v$, and
\[
 d=uR+vS,\qquad R,S\ge1,
\]
where $R,S$ are the degrees of the components of the inverse
automorphism. Thus $u+v\le d$. The two ratios in \eqref{eq:mnpair}
are $m(u+v)/[n(u+v)]$ and $mu/(nu)$, and $m(u-v)<0$.
By \cite[Proposition~5.20]{VGG} we obtain a standard polynomial
$(m,n)$-pair $(P,Q)$ with $\en_{1,0}(P)=mA$ and degrees
$m(u+v),n(u+v)$. Since we have only composed with
automorphisms of the source, $(P,Q)$ is still a counterexample.

Put $t=\gcd(u,v)$ and $(u,v)=t(\alpha,\beta)$. By
\cite[Remark~5.12 and Proposition~5.19]{VGG} with $l=1$,
$A$ is a regular corner point and $t>1$. Since
\[
 3\le s:=\alpha+\beta\le\alpha R+\beta S=d/t
\]
and $d$ is a product of two distinct primes, $t$ is prime.
As in the proof of
Lemma~\ref{lem:normalize}, $A=A_k$ and the first corner is of
type~II.b. If $k>0$, \cite[Theorem~7.6(3), (7) and (8)]{VGG}
gives $1<q_0\mid d_k\mid t$, $q_k\mid t$ and $q_k\nmid q_0$.
Primality forces $q_0=t$, contrary to $q_k\nmid q_0$.
Thus $A=A_0$, and Proposition~\ref{prop:edge} gives
$1<\Delta\mid\beta-\alpha$.

If $s=d/t$, then $u+v=d$ and $(d,t)$ is one of
$(21,3),(21,7),(35,5),(35,7)$. Splitting $d/t$ as $\alpha+\beta$
now gives exactly the nine vertices in the proof of
Lemma~\ref{lem:shortlist}. The remaining steps of that proof
use only the restrictions on the starting triple and give
$(\rho,\sigma)=(3,-1)$ and $d=7t$. Since $nt=105/7=15$,
the parallel-edge calculation in the proof of Lemma~\ref{lem:ratio}
then gives, without assuming $\JC(104)$,
\[
 \gamma=\frac{nt-1}{n-m}=\frac{14}{n-m},\qquad
 \gamma\in
 \begin{cases}
 \{4,5\}   &\text{if }d=21,\\
 \{6,7,8\} &\text{if }d=35.
 \end{cases}
\]
For $d=21$ the quotient is $14/3$, $7$ or $14$, and for $d=35$
it is $14$. None is admissible. Hence $s<d/t$.

If $d=21$, then $t=7$ would give $s<3$. Thus $t=3$ and $s\le6$.
Since $0<\alpha<\beta$ and $\gcd(\alpha,\beta)=1$, either
$\alpha=1$ or $(\alpha,\beta)=(2,3)$. In the first case
\eqref{eq:aux} forces $j=2$, so $\Delta=1$ by \eqref{eq:direction}.
In the second case $\beta-\alpha=1$. Both cases are impossible.

It remains to consider $d=35$, so $(m,n)=(2,3)$. We can exclude
$s=3$ since then $\beta-\alpha=1$. If $t=7$, then $s<5$ forces
$s=4$, giving $(\deg P,\deg Q)=(56,84)$.

If $t=5$, then $s\in\{4,5,6\}$. For $s=4$ or $6$, coprimality
gives $\alpha=1$ and $\beta=3$ or $5$, respectively. Now
$2\le j\le4$ and $\Delta>1$ divides both $j-1$ and $\beta-1$.
Thus $j=3$ and $\Delta=2$. By \eqref{eq:direction} and
\eqref{eq:length}, we would have
\[
 \frac{10}{3}<h\le\frac{15}{4}
 \quad\text{or}\quad
 \frac{10}{3}<h\le\frac{25}{7},
\]
neither of which admits an integer $h$. Hence $s=5$, giving
$(\deg P,\deg Q)=(50,75)$.

Thus a Jacobian pair of degrees $(70,105)$ would yield one of
degrees $(50,75)$ or $(56,84)$. We use $\JC(84)$ from~\cite{Moh}
only to exclude these two possibilities.
\end{proof}

\end{document}